\documentclass[11pt,reqno]{amsart}
\usepackage[T1]{fontenc}
\usepackage{lmodern}
\usepackage{amssymb,mathtools}
\usepackage{microtype}
\usepackage[a4paper,textwidth=151mm,textheight=236mm,centering]{geometry}
\usepackage{enumitem}
\usepackage{needspace}
\usepackage[hidelinks]{hyperref}

\newcommand{\Z}{\mathbb Z}
\newcommand{\Q}{\mathbb Q}
\newcommand{\R}{\mathbb R}
\newcommand{\PP}{\mathbb P}

\newcommand{\sfrel}{\mathrel{\sim_{\mathrm{sf}}}}
\newtheorem{theorem}{Theorem}[section]
\newtheorem{proposition}[theorem]{Proposition}
\newtheorem{lemma}[theorem]{Lemma}
\newtheorem{question}[theorem]{Question}
\theoremstyle{definition}
\newtheorem{definition}[theorem]{Definition}
\newtheorem{example}[theorem]{Example}
\numberwithin{equation}{section}
\setlist[enumerate]{leftmargin=2.8em,label=\textup{(\roman*)},itemsep=2pt,topsep=4pt}

\title[Signed fan equivalence and cohomological rigidity]{Signed fan equivalence and cohomological rigidity for certain generalized Bott manifolds}
\author{Akihiro Higashitani}
\address{Department of Pure and Applied Mathematics, Graduate School of Information Science and Technology, Osaka University, Suita, Osaka 565-0871, Japan}
\email{higashitani@ist.osaka-u.ac.jp}
\author{Binnan Tu}
\address{Department of Pure and Applied Mathematics, Graduate School of Information Science and Technology, Osaka University, Suita, Osaka 565-0871, Japan}
\email{u244520i@ecs.osaka-u.ac.jp}
\date{}
\subjclass[2020]{Primary 14M25; Secondary 57R19, 14J45.}
\keywords{Generalized Bott manifold, cohomological rigidity, Fano manifold, primitive relation, signed fan equivalence}
\hypersetup{pdftitle={Signed fan equivalence and cohomological rigidity for certain generalized Bott manifolds},pdfauthor={Akihiro Higashitani and Binnan Tu},pdfsubject={Generalized Bott manifolds and cohomological rigidity}}

\begin{document}

\begin{abstract}
We introduce signed fan equivalence, which identifies the underlying simplicial complexes of two fans and matches their primitive ray generators up to signs by a lattice isomorphism. 
For generalized Bott manifolds all of whose primitive collections have at least three rays, 
we prove that an isomorphism of integral cohomology rings implies signed fan equivalence if both manifolds are Fano or, 
for at least one of them, every nonzero coefficient in its primitive relations is one. 
This yields cohomological rigidity for this class. 
We also provide counterexamples showing that signed fan equivalence can fail if the lower bound on the sizes of primitive collections is dropped, 
or if neither condition on primitive relations is imposed.
\end{abstract}

\maketitle

\section{Introduction}\label{sec:intro}

A toric manifold is a complete nonsingular complex toric variety. 
Its integral cohomology is concentrated in even degrees and is generated by the classes of its torus-invariant divisors. 
The associated fan describes the defining ideal of the integral cohomology ring. 
This leads to the cohomological rigidity problem, which asks the following question.
\begin{question}\label{q:cohom}
Let $X$ and $Y$ be toric manifolds.
If their integral cohomology rings $H^*(X;\Z)$ and $H^*(Y;\Z)$ are isomorphic as graded rings, are $X$ and $Y$ diffeomorphic? 
\end{question}
A class of toric manifolds is called \emph{cohomologically rigid} if the graded integral cohomology ring determines the diffeomorphism type within that class. 
Masuda and Suh proposed the corresponding question for homeomorphisms in \cite[Problem~1]{MS}. We use the formulation considered in \cite{CHJ}. 
Recently, Fu, Gong, Ivanov and Li constructed toric manifolds with isomorphic integral cohomology rings but different homotopy types \cite{GL}.
Thus, the problem has a negative answer in general, and it is natural to investigate cohomological rigidity for specific classes of toric manifolds. 

Bott manifolds have been one of the central families in this problem. 
An ordinary Bott tower is an iterated projective bundle with fiber $\PP^1$ at each stage, 
and a Bott manifold is its top stage. Choi, Hwang and Jang proved cohomological rigidity for all Bott manifolds \cite{CHJ}. 
For generalized Bott towers, whose fibers may be higher-dimensional projective spaces, 
Choi, Masuda and Suh proved cohomological rigidity at height two and showed that the cohomology ring detects products of complex projective spaces \cite[Theorems~1.1 and~1.3]{CMS}. 
Choi and Park established cohomological rigidity for all toric manifolds with second Betti number two \cite{CP}. 
These results make generalized Bott manifolds a natural setting in which to study rigidity for towers of arbitrary height. 
Cohomological rigidity for Fano Bott manifolds was proved by describing operations on the matrices associated with their fans \cite{HK}.
The proof also gives a lattice isomorphism that matches the primitive ray generators up to signs and preserves the underlying simplicial complex of the fan.
We call this relation \emph{signed fan equivalence} (see Definition~\ref{def:signed}). The same condition on primitive ray generators appears in \cite[Lemma~2.3]{HKM}. 
Signed fan equivalence implies diffeomorphism for generalized Bott manifolds by \cite[Lemma~2.3]{HKM}. 
This naturally leads to the question whether the cohomology ring also determines the signed fan equivalence class of a Fano generalized Bott manifold: 
Does the integral cohomology ring of a Fano generalized Bott manifold determine its fan up to signed fan equivalence? 

We answer this question when every projective fiber has dimension at least two. 
The same conclusion holds under a different condition on the primitive relations. 
Recall that a primitive collection is a minimal set of rays contained in no cone of the fan. 
The primitive collections of a generalized Bott fan form disjoint blocks, and a fiber $\PP^{d-1}$ corresponds to a block of size $d$. 
The primitive relation of a block expresses the sum of its primitive ray generators as a positive linear combination of the generators of a cone. 
Note that a toric manifold is Fano if and only if for every primitive collection,
its size is strictly greater than the sum of the coefficients on the right-hand side of the primitive relation (see \cite[Proposition~2.3.6]{Ba2}).
We say that the fan satisfies \textup{(U)} (the \emph{unit condition}) if every nonzero coefficient on the right-hand side of each primitive relation is one. 
See Section~\ref{sec:prelim} for more details. 

The following is the main theorem of this paper. 
\begin{theorem}\label{thm:main}
Let $X$ and $Y$ be generalized Bott manifolds such that every primitive collection of each fan has at least three rays. 
Suppose that either both $X$ and $Y$ are Fano or at least one of them satisfies \textup{(U)}. 
If \[ H^*(X;\Z)\cong H^*(Y;\Z)\] as graded rings, then the fans of $X$ and $Y$ are signed fan equivalent. 
In particular, $X$ and $Y$ are diffeomorphic. 
\end{theorem}

The paper is organized as follows. 
Section~\ref{sec:prelim} introduces the necessary background on generalized Bott manifolds, their fans and cohomology rings, and signed fan equivalence.
In Section~\ref{sec:proof}, we establish the key lemmas and prove Theorem~\ref{thm:main}. 
Finally, Section~\ref{sec:examples} provides counterexamples showing that the assumptions in our main theorem cannot be omitted in general.

\section*{Acknowledgements}
The first named author was supported by JSPS KAKENHI Grant Numbers JP24K00521 and JP24K00534.

\bigskip
\section{Preliminaries}\label{sec:prelim}

In this section, we introduce the necessary materials, 
e.g., primitive collections, primitive relations, generalized Bott manifolds and their associated fans and cohomology rings, and signed fan equivalence. 
\subsection{Primitive collections and primitive relations}
Let $N$ be a lattice of rank $n$ and let $N_{\R}=N\otimes_{\Z}\R$. 
\begin{itemize}
\item A \emph{fan} in $N$ is a finite collection of strongly convex rational polyhedral cones in $N_{\R}$, closed under taking faces, 
such that the intersection of any two cones is a face of each. 
\item A fan is called \emph{complete} if its cones cover $N_{\R}$. 
\item We write $\Sigma(1)$ for the set of one-dimensional cones, called \emph{rays}, and $v_\rho$ for the primitive generator of a ray $\rho$. 
\item A fan is said to be \emph{nonsingular} if the primitive ray generators of every cone form a part of a $\Z$-basis of $N$. 
Note that every cone of a nonsingular fan is simplicial. 
\item For a nonsingular fan $\Sigma$, its underlying simplicial complex $K(\Sigma)$ means an abstract simplicial complex 
on the vertex set $\Sigma(1)$ whose faces are the sets of rays spanning cones of $\Sigma$. 
\end{itemize}

Recall the following definitions from \cite{Ba}.
\begin{definition}[Primitive collections and primitive relations]
A nonempty subset $P\subseteq\Sigma(1)$ is a \emph{primitive collection} if $P$ does not span a cone and every proper subset does. 
Suppose that $\Sigma$ is complete and nonsingular. Then, for any primitive collection $P$, 
there is a unique cone $\sigma(P)$ whose relative interior contains $\sum_{\rho\in P}v_\rho$. 
The corresponding \emph{primitive relation} is 
\[ \sum_{\rho\in P}v_\rho   =\sum_{\eta\in\sigma(P)(1)}a_\eta v_\eta, \text{ where }\, a_\eta\in\Z_{>0}.\]
When $\sigma(P)={\bf 0}$, we regard the right-hand side as zero. 
The \emph{degree} of this relation is $\deg P=|P|-\sum_\eta a_\eta$. 
\end{definition}
A complete nonsingular toric variety is \emph{Fano} if its anticanonical bundle is ample. 
By \cite[Proposition~2.3.6]{Ba2}, this is equivalent to the condition that every primitive relation has positive degree.

\subsection{Primitive relations of generalized Bott manifolds} 
First, we recall generalized Bott manifolds. 
\begin{definition}[Generalized Bott manifolds]
A \emph{generalized Bott tower} of height $m$ is a sequence
\[ B_m\longrightarrow B_{m-1}\longrightarrow\cdots\longrightarrow B_1 \longrightarrow B_0=\{\mathrm{pt}\} \;\;\text{ with }\;\; B_i=\PP_{B_{i-1}}\!\left(\bigoplus_{r=1}^{d_i}L_{i,r}\right),\]
where $d_i\ge2$ and the $L_{i,r}$ are complex line bundles and $\PP(E)$ parametrizes one-dimensional quotients of $E$. 
Its top stage $B_m$ is called a \emph{generalized Bott manifold}. 
\end{definition}
By Batyrev \cite[Corollary~4.4]{Ba}, generalized Bott manifolds $X$ correspond to fans $\Sigma_X$ whose primitive collections are pairwise disjoint, called splitting fans. 
Write $\Sigma_X$ for the fan of $X$. Its primitive collections are the pairwise disjoint blocks 
\[ P_i=\{\rho_{i,1},\ldots,\rho_{i,d_i}\}\;\;\text{ for }\;\;1\le i\le m\]
with $\dim_{\mathbb C}X=\sum_i(d_i-1)$. For $S\subseteq\Sigma_X(1)$, we have 
\begin{equation*}
 S\text{ spans a cone of }\Sigma_X  \quad\Longleftrightarrow\quad  P_i\nsubseteq S\text{ for every }i. 
\end{equation*}
Write $v_{i,r}=v_{\rho_{i,r}}$. Then the primitive relations are of the form 
\[ \sum_{r=1}^{d_i}v_{i,r} =\sum_{j>i}\sum_{r=1}^{d_j}c_{i,j,r}v_{j,r}\;\;\text{ for }\;\;1\le i\le m,\]
where only later blocks occur in the right-hand side of each primitive relation \cite[Sections~2 and~3]{Su}. 
For each pair $i<j$, the coefficients satisfy
\begin{equation}\label{eq:zero}
 \begin{gathered}
 c_{i,j,r}\in\Z_{\ge0}\;\;\text{ for }\;\;1\le r\le d_j\quad\text{and}\quad c_{i,j,r}=0\;\;\text{ for at least one }r.
 \end{gathered}
\end{equation}
In fact, the support of each right-hand side spans a cone, so it cannot contain any entire primitive collection. 

We consider the following condition: 
\begin{equation*}\tag{U}\label{eq:unit}
 c_{i,j,r}\in\{0,1\}\qquad\text{for all }i<j\text{ and }r.
\end{equation*}
Note that the Fano condition is equivalent to 
\begin{equation*}\tag{F}\label{eq:fano}
 \sum_{j>i}\sum_{r=1}^{d_j}c_{i,j,r}\le d_i-1 \;\;\text{ for }\;\; 1\le i\le m. 
\end{equation*}

\subsection{Cohomology rings of generalized Bott manifolds}
Next, we choose generators of cohomology rings of generalized Bott manifolds directly from their primitive relations. 
Consider the surjection 
\[ V:\Z^{\Sigma_X(1)}\longrightarrow N\;\;\text{ with }\;\; e_\rho\longmapsto v_\rho, \]
where $e_\rho$ is a standard basis vector of $\Z^{\Sigma_X(1)}$. 
After deleting one ray from each block, the remaining rays generate a maximal cone and form a $\Z$-basis of $N$.
Let $L=\mathrm{Ker}V$. Then by projecting it onto the deleted coordinates, we can identify $L$ with $\Z^m$. Under this projection, we see that the vectors
\[ r_i=\sum_{r=1}^{d_i}e_{\rho_{i,r}} -\sum_{j>i}\sum_{r=1}^{d_j}c_{i,j,r}e_{\rho_{j,r}} \qquad(1\le i\le m)\]
form a triangular matrix with diagonal entries one. Hence $r_i$'s form a $\Z$-basis of $L$. 

Let $D_\rho\in H^2(X;\Z)$ be the class of the invariant divisor associated with $\rho$. 
The linear relations among these classes give an identification between $H^2(X;\Z)$ and $L^\vee$, and 
$D_\rho$ corresponds to the restriction of $e_\rho^\vee$ to $L$ \cite[Proposition~2.1]{HKM}. 
Let $x_1,\ldots,x_m \in L^\vee$ be the dual basis of $r_1,\ldots,r_m$. Then we see that
\[ D_{\rho_{j,r}}=x_j-\alpha_{j,r},\;\;\text{ where }\;\; \alpha_{j,r}=\sum_{i<j}c_{i,j,r}x_i.\]
The remaining relations in the presentation of the cohomology are 
the products of the divisor classes in the primitive collections \cite[Proposition~2.1]{HKM}. We obtain
\begin{equation}\label{eq:ring}
\begin{split}
&H^*(X;\Z)\cong R=\Z[x_1,\ldots,x_m]/(f_1,\ldots,f_m), \\
&\text{where }\;\; f_j=\prod_{r=1}^{d_j}(x_j-\alpha_{j,r})\;\;\text{ and }\;\; \alpha_{j,r}=\sum_{i<j}c_{i,j,r}x_i.
\end{split}
\end{equation}
For the algebraic arguments, we let $\deg x_i=1$ and write $R_1\cong H^2(X;\Z)$ for the degree-one component of $R$. 
We use the same symbols for the variables of the polynomial ring and their classes in $R$. 

\begin{definition}[Legal order and leaf]
Draw an arrow $i\to j$ if $c_{i,j,r}>0$ for some $r$. 
An ordering of the blocks is called \emph{legal} if every arrow points from an earlier block to a later one. The ordering of the Bott tower is legal.  
Any legal reordering preserves the triangular form of \eqref{eq:ring}, the conditions \eqref{eq:zero} and \eqref{eq:unit}, and the inequalities \eqref{eq:fano}. 
We call a block $p$ a \emph{leaf} if it has no incoming arrow. Equivalently, all $\alpha_{p,r}$ vanish and $f_p=x_p^{d_p}$. 
Every nonempty presentation has a leaf, and any chosen leaf can be put first in a legal order. 
\end{definition}

\subsection{Signed fan equivalence}
The following notion plays a central role in this paper. 
\begin{definition}[Signed fan equivalence]\label{def:signed}
Let $\Sigma$ and $\Sigma'$ be complete nonsingular fans in lattices $N$ and $N'$, respectively. 
We call them \emph{signed fan equivalent} if there are a bijection $\pi:\Sigma(1)\to\Sigma'(1)$ 
inducing an isomorphism $K(\Sigma)\cong K(\Sigma')$, a lattice isomorphism $U:N\to N'$, and signs $\epsilon_\rho\in\{1,-1\}$ such that 
\[ U(v_\rho)=\epsilon_\rho v'_{\pi(\rho)} \;\;\text{ for any }\;\;\rho\in\Sigma(1).\]
For toric manifolds $X$ and $Y$ associated with these fans, we write $X\sfrel Y$. 
The \emph{signed fan} of $X$ means its fan considered up to this equivalence.

By \cite[Lemma~2.3]{HKM}, signed fan equivalent generalized Bott manifolds are diffeomorphic. 
\end{definition}

By the standard presentation of the cohomology ring of a toric manifold \cite[Proposition~2.1]{HKM}, 
signed fan equivalence is equivalent to the existence of a bijection $\pi$ between the rays preserving primitive collections, signs $\epsilon_\rho\in\{1,-1\}$, 
and an isomorphism $G:H^2(X;\Z)\to H^2(Y;\Z)$ satisfying $G(D_\rho)=\epsilon_\rho D'_{\pi(\rho)}$ for every ray $\rho$.

\bigskip
\section{Proof of the main theorem}\label{sec:proof}

The goal of this section is to prove Theorem~\ref{thm:main}. 
Throughout this section, we consider graded rings of the form \eqref{eq:ring} with $d_i \geq 3$. 

\subsection{Lemmas for the proof} 

For $0\le k\le m$, put
\[
 R_{\le k}=\Z[x_1,\ldots,x_k]/(f_1,\ldots,f_k),
 \qquad R_{\le0}=\Z.
\]

\begin{lemma}\label{lem:basis}
For every $1\le k\le m$, one has the direct sum decomposition
\[ R_{\le k}=\bigoplus_{a=0}^{d_k-1}R_{\le k-1}x_k^a\]
as $R_{\le k-1}$-modules. 
The natural maps $R_{\le k}\to R$ are injective, and
\[
 \{x_1^{a_1}\cdots x_m^{a_m}:0\le a_i<d_i\}
\]
is a $\Z$-basis of $R$, called the standard monomial basis. 
\end{lemma}
\begin{proof}
The polynomial $f_k$ is monic of degree $d_k$ in $x_k$. Division by a
monic polynomial works over any coefficient ring and gives a unique
remainder of degree less than $d_k$. Consequently,
$R_{\le k}=R_{\le k-1}[x_k]/(f_k)$ is a free $R_{\le k-1}$-module with a basis as above. 
In particular, the natural homomorphism $R_{\le k-1}\to R_{\le k}$ is injective.
By iterating this argument, we obtain all the claims. 
\end{proof}
By this lemma, we can identify $R_{\le k}$ with the subring of $R$ generated by $x_1,\ldots,x_k$. 
The same description is applicable for any legal reordering of the variables. 
In particular, $R$ is torsion-free, and all monomials of degree at most two are linearly independent over $\Z$. 


For a non-leaf $j$, some variable occurs in one of $\alpha_{j,1},\ldots,\alpha_{j,d_j}$ and is absent from another by \eqref{eq:zero}. 
Hence, at least two of these forms are distinct. Introduce an indeterminate $t_p$ for each leaf $p$. 
For every non-leaf $i$, choose $r_i\in\{1,\ldots,d_i\}$. We recursively define a homomorphism of polynomial rings 
\[ \sigma:\Q[x_1,\ldots,x_m]\longrightarrow\Q[t_p:p\text{ is a leaf}]\]
by the assignments
\[ \sigma(x_i)= \begin{cases}
  t_i & \text{if $i$ is a leaf},\\
  \sigma(\alpha_{i,r_i}) & \text{otherwise}.
 \end{cases}\]
The form $\alpha_{i,r_i}$ involves only preceding variables. Thus this
recursion gives an integral linear form $\sigma(x_i)$ in the $t_p$
with $p\le i$.

\begin{lemma}\label{lem:separate}
For every nonzero linear form $\ell\in\Q[x_1,\ldots,x_m]_1$, we can choose $r_i\in\{1,\ldots,d_i\}$ for each non-leaf $i$ such that $\sigma(\ell)\ne0$.
\end{lemma} 
\begin{proof}
Write $\ell=ax_j+\beta$, where $a\ne0$ and $\beta \in \Q[x_1,\ldots,x_{j-1}]_1$, and argue by induction on $j$. 
If $j$ is a leaf, then $\sigma(x_j)=t_j$ and the images of preceding variables do not involve $t_j$. 
Thus, the coefficient of $t_j$ in $\sigma(\ell)$ is $a$. 

Let $j$ be a non-leaf and recall that $\alpha_{j,r}=\sum_{i<j}c_{i,j,r}x_i$. 
Then there exists an earlier block $i<j$ with a nonzero coefficient list.
By \eqref{eq:zero}, there exist $r,s\in\{1,\ldots,d_j\}$ such that $c_{i,j,r}>0$ and $c_{i,j,s}=0$.
Hence $\alpha_{j,r}-\alpha_{j,s}$ is a nonzero linear form in the preceding variables.
By the induction hypothesis, we can choose and fix the indices before $j$ so that $\sigma(\alpha_{j,r}-\alpha_{j,s})\ne0$.
Then the two choices $r_j=r$ and $r_j=s$ give 
\[ a\sigma(\alpha_{j,r})+\sigma(\beta)  \quad\text{and}\quad  a\sigma(\alpha_{j,s})+\sigma(\beta)\]
as the respective values of $\sigma(\ell)$. The common term $\sigma(\beta)$ is fixed, and their difference is
\[a\sigma(\alpha_{j,r}-\alpha_{j,s})\ne0.\]
Thus at least one choice gives $\sigma(\ell)\ne0$. Choices after $j$ do not affect this value.
\end{proof}

\begin{lemma}\label{lem:binaryquot}
For every non-leaf $j$, there exist a leaf $p<j$, integers $c_1,\ldots,c_{d_j}$ with at least two distinct values, 
and a graded homomorphism
\[ \Psi:R_{\le j}\otimes_{\Z}\Q\longrightarrow B_j=\Q[u,v]\Big/\Big(u^{d_p},\,\prod_{r=1}^{d_j}(v-c_ru)\Big)\]
such that $\Psi(x_p)=u$, $\Psi(x_j)=v$, and $\Psi(x_i)\in\Z u$ for every $i<j$.
\end{lemma}
\begin{proof}
Choose $r,s$ with $\alpha_{j,r}\ne\alpha_{j,s}$. By Lemma~\ref{lem:separate}, there is $\sigma$ for which $\sigma(\alpha_{j,r}-\alpha_{j,s})\ne0$. 
Choose a leaf $p<j$ such that the coefficient of $t_p$ in this image is nonzero.
For $i<j$, let $a_i\in\Z$ be the coefficient of $t_p$ in $\sigma(x_i)$.
By specializing $t_p\mapsto u$ and $t_\ell\mapsto0$ for every other leaf $\ell$, $\sigma(x_i)$ is sent to $a_i u$.
Therefore, we can make the assignments 
\[ x_i\longmapsto a_i u\quad(i<j)\;\;\text{ and }\;\; x_j\longmapsto v.\]
These define a graded homomorphism of polynomial rings $\Q[x_1,\ldots,x_j]\to\Q[u,v]$.
In particular, $a_p=1$ and $a_i=0$ for every other leaf $i<j$. 
Since $\alpha_{j,h}=\sum_{i<j}c_{i,j,h}x_i$, its image is $c_hu$, where $c_h=\sum_{i<j}c_{i,j,h}a_i\in\Z$. 
Thus, $x_j-\alpha_{j,h}$ maps to $v-c_hu$.
The integers $c_h$ satisfy $c_r\ne c_s$ by the choice of $p$. 

To obtain a homomorphism $R_{\le j}\otimes_{\Z}\Q\to B_j$, we check that each defining relation maps to zero in $B_j$.
For a non-leaf $i<j$, the factor $x_i-\alpha_{i,r_i}$ of $f_i$ already maps to zero under $\sigma$ and remains zero after specialization, so $f_i$ maps to zero.
The image of $f_p=x_p^{d_p}$ is $u^{d_p}=0$. 
Every other leaf variable $x_i$ with $i<j$ maps to zero, and so does its relation $x_i^{d_i}$. 
Finally, the image of $f_j$ is $\prod_{h=1}^{d_j}(v-c_hu)$, the second defining relation of $B_j$. 
Consequently, the assignment induces a graded homomorphism $\Psi$, as required.  
\end{proof}


\begin{lemma}\label{lem:nonvanish}
Let $D\ge2$, $e\ge3$, and let $c_1,\ldots,c_e\in\Q$ take at least two distinct values. In the ring
\[
 B=\Q[u,v]\Big/\Big(u^D,\,\prod_{r=1}^e(v-c_ru)\Big),
\]
one has $(av+bu)^D\ne0$ for every $a,b\in\Q$ with $a\ne0$.
\end{lemma}
\begin{proof}
Suppose $(av+bu)^D=0$. If $D<e$, then the degree $D$ part of the defining ideal is $\Q u^D$, 
whereas the coefficient of $v^D$ in $(av+bu)^D$ is $a^D\ne0$, a contradiction. 
Thus, $D\ge e$. Moreover, we see that \[ (av+bu)^D=C u^D+H(u,v)\prod_{r=1}^e(v-c_ru) \in \Q[u,v],\]
where $C\in\Q$ and $H$ is homogeneous of degree $D-e$.
Setting $u=1$ and $v=T$ shows that $\prod_r(T-c_r)$ divides $P(T)=(aT+b)^D-C$.
The divisor has at least two distinct roots and $e\ge3$ real roots counted with multiplicity.
If $C=0$, then $P$ has only one distinct root, a contradiction. 
Thus, $C\ne0$. Since the equation $x^D=C$ has at most two real solutions, $P(T)$ has at most two real roots. 
By differentiating $P(T)$, we see that $P'(T)=Da(aT+b)^{D-1}$. 
At any root $t$ of $P(T)$, we have $(at+b)^D=C\ne0$, so $P'(t)\ne0$.
Thus every real root of $P(T)$ is simple, and $P(T)$ has at most two real roots counted with multiplicity. 
This is a contradiction since the divisor has at least three real roots counted with multiplicity. 
\end{proof}

Suppose $m>0$. Since $R \otimes_\Z \Q$ is a finite-dimensional graded algebra, every element of positive degree is nilpotent. Define
\begin{align*} &\nu_R(z)=\min\{k\ge1:z^k=0\}\;\;\text{for}\;\; z\in(R \otimes_\Z \Q)_1 \setminus\{0\}, \quad\text{and}\\
&q(R)=\min\{\nu_R(z): z\in(R \otimes_\Z \Q)_1 \setminus\{0\}\}.\end{align*}
The integer $q(R)$ is an invariant of the graded ring.

\begin{proposition}\label{prop:leaf}
Let $q_0=\min\{d_p:p\text{ is a leaf }\}$. Then $q(R)=q_0$ and 
\[\{z\in(R \otimes_\Z \Q)_1:z^{q_0}=0\} = \{a x_p \mid a\in\Q,\ p\text{ is a leaf},\ d_p=q_0\}.\]
In particular, the primitive elements of $R_1$ satisfying $z^{q(R)}=0$ are precisely $\pm x_p$ for leaves $p$ of size $q(R)$. 
\end{proposition}
\begin{proof}
Take $z \in (R \otimes_\Z \Q)_1 \setminus \{0\}$ with $z^{q_0}=0$. 
Choose the largest index $j$ occurring in $z$ and write
\[ z=ax_j+\beta \;\text{ with }\; a\in\Q\setminus\{0\}\;\text{ and }\; \beta\in(R_{\le j-1}\otimes_{\Z}\Q)_1\]
By Lemma~\ref{lem:basis}, the natural map
$R_{\le j}\otimes_{\Z}\Q\longrightarrow R\otimes_{\Z}\Q$
is injective, so the equality $z^{q_0}=0$ already holds in
$R_{\le j}\otimes_{\Z}\Q$.

Suppose that $j$ is a non-leaf. Then Lemma~\ref{lem:binaryquot} gives a leaf $p<j$ and a homomorphism with $\Psi(z)=av+bu$ for some $b\in\Q$.
Since $d_p\ge q_0$, the vanishing of $z^{q_0}$ would imply $\Psi(z)^{d_p}=0$. 
On the other hand, Lemma~\ref{lem:nonvanish} with $D=d_p$ and $e=d_j\ge3$ claims the opposite conclusion, a contradiction. Hence, $j$ is a leaf. 

Since $d_j\ge q_0$ and 
\[ R_{\le j}\otimes_{\Z}\Q =(R_{\le j-1}\otimes_{\Z}\Q)[x_j]/(x_j^{d_j}),\]
we see that 
\[ 0=z^{q_0} =a^{q_0}x_j^{q_0}  +q_0a^{q_0-1}\beta x_j^{q_0-1}  +\sum_{k=0}^{q_0-2}\binom{q_0}{k}a^k\beta^{q_0-k}x_j^k\]
by expanding over $R_{\le j-1}\otimes_{\Z}\Q$. 
If $d_j>q_0$, since $x_j^\ell$ for $0\leq \ell <d_j$ belongs to the basis in Lemma~\ref{lem:basis}, 
every coefficient must vanish, a contradiction to $a^{q_0}\ne0$. Thus $d_j=q_0$. 
Then $x_j^{q_0}=0$, and $q_0a^{q_0-1}\beta=0$. Since $q_0a^{q_0-1}$ is a nonzero rational scalar, we obtain that $\beta=0$ and $z=ax_j$.

Conversely, for a leaf $p$ with $d_p=q_0$, we have $x_p^{q_0}=0$ by $f_p=x_p^{q_0}$, 
while $x_p^{q_0-1}\ne0$ holds because it is a standard monomial in Lemma~\ref{lem:basis}. 
This proves the equality in the statement of Proposition~\ref{prop:leaf}. 
For every nonzero element $z$ in that set, we know that $\min\{q : z^q=0\}=q_0$, so $q(R)=q_0$. 
\end{proof}

\begin{lemma}\label{lem:triangular}
Let $R$ and $R'$ be rings of the form \eqref{eq:ring} satisfying \eqref{eq:zero} with generators $x_1,\ldots,x_m$ and $y_1,\ldots,y_{m'}$ and block sizes $d_i$ and $d'_j$, respectively. 
For every graded ring isomorphism $F:R\to R'$,
one has $m=m'$, and there are legal orders $i_1,\ldots,i_m$ and $j_1,\ldots,j_m$ such that, for every $k$, 
\begin{equation}\label{eq:triangular}
 d_{i_k}=d'_{j_k} \;\;\text{ and }\;\; F(x_{i_k})=\epsilon_k y_{j_k}+\sum_{r=1}^{k-1}b_{kr}y_{j_r} \text{ with } \epsilon_k\in\{1,-1\}\text{ and } b_{kr}\in\Z 
\end{equation}
holds. For these orders, let
\[ A_k=\frac{\Z[x_{i_1},\ldots,x_{i_k}]}{(f_{i_1},\ldots,f_{i_k})} \subseteq R \;\;\text{ and }\;\;
 A'_k=\frac{\Z[y_{j_1},\ldots,y_{j_k}]}{(f'_{j_1},\ldots,f'_{j_k})} \subseteq R'.\]
Then the inclusions are those of Lemma~\ref{lem:basis}, and $F(A_k)=A'_k$ holds for every $k$.
\end{lemma}
\begin{proof}
Via the graded ring isomorphism $F$, we have
$m=\operatorname{rank}_{\Z}R_1=\operatorname{rank}_{\Z}R'_1=m'$.
We prove the assertions by induction on $m$. The case $m=0$ is immediate. 

Suppose $m>0$. The common value $q=q(R)=q(R')$ is preserved by $F$. 
By Proposition~\ref{prop:leaf}, we can choose leaves $p,p'$ with $d_p=d_{p'}'=q$ such that $F(x_p)=\epsilon_1y_{p'}$ with $\epsilon_1\in\{1,-1\}$. 
In fact, any leaf $p$ with $d_p=q$ gives $x_p$ satisfying $F(x_p)^q=0$. 
Thus $F$ induces an isomorphism $\overline F:R/(x_p)\longrightarrow R'/(y_{p'})$. 
Since $p$ is a leaf, $f_p=x_p^{d_p}$ vanishes when $x_p=0$. 
Thus $R/(x_p)$ is obtained by deleting $x_p$ and $f_p$ and setting $x_p=0$ in the remaining relations. This is similar for $R'/(y_{p'})$. 
The block sizes and the lists of coefficients for pairs of surviving blocks are unchanged, 
so the coefficients remain nonnegative integers and each list still contains a zero, as required by \eqref{eq:zero}. 
These presentations still satisfy the assumptions, so we can apply the induction hypothesis. 
Write $i_2,\ldots,i_m$ and $j_2,\ldots,j_m$ for the resulting legal orders. 
By prepending $i_1=p$ and $j_1=p'$, we obtain legal orders for $R$ and $R'$ since the deleted vertices are leaves. 
The sizes at the first position are both $q$, and the remaining sizes match by induction. 

For $k\ge2$, let 
\[ \overline L_k:=\bigoplus_{r=2}^k\Z\overline x_{i_r}\;\;\text{ and }\;\; \overline M_k:=\bigoplus_{r=2}^k\Z\overline y_{j_r} 
\;\;\text{ with }\;\; \overline L_1:=0 \;\text{ and }\; \overline M_1:=0,\]
where $\overline{\;\cdot\;}$ denotes the quotient class. 
By the induction hypothesis, $\overline F$ identifies the subrings generated by the first $k-1$ surviving variables.
By taking degree-one parts, we obtain $\overline F(\overline L_k)=\overline M_k$.
Since $\overline F(\overline L_{k-1})=\overline M_{k-1}$ as well,
$\overline F$ induces an isomorphism of the quotients
\[ \overline L_k/\overline L_{k-1} \longrightarrow\overline M_k/\overline M_{k-1}.\]
Each group is free of rank one, generated by the class of
$\overline x_{i_k}$ or $\overline y_{j_k}$. Consequently,
\[ \overline F(\overline x_{i_k}) =\epsilon_k\overline y_{j_k}   +\sum_{r=2}^{k-1}b_{kr}\overline y_{j_r} \;\;\text{ with }\;\; \epsilon_k\in\{1,-1\}.\]
The kernel of $R'_1\to(R'/(y_{p'}))_1$ is $\Z y_{p'}$.
Therefore, lifting this equality adds only an integral multiple of $y_{p'}=y_{j_1}$ and gives \eqref{eq:triangular}. 

For each $k$, the first $k$ images in \eqref{eq:triangular} are
related to $y_{j_1},\ldots,y_{j_k}$ by an integral triangular matrix
with diagonal entries $\epsilon_1,\ldots,\epsilon_k$ and determinant $\pm1$. 
Hence, \[F\left(\bigoplus_{r=1}^k\Z x_{i_r}\right)  =\bigoplus_{r=1}^k\Z y_{j_r}.\] 
Since these degree-one lattices generate $A_k$ and $A'_k$ as rings, we obtain $F(A_k)=A'_k$, as required. 
\end{proof}

For convenience of notation, in what follows, we index the blocks of both presentations by $1,\ldots,m$ according to the legal orders in Lemma~\ref{lem:triangular}. 
Thus, $d_i=d'_i$ for every $i$, and $d_i$ denotes this common size.
The generators of $R$ and $R'$ are denoted by $x_i$ and $y_i$, respectively. 
Moreover, $F(R_{\le k})=R'_{\le k}$ holds for every $k$.

\bigskip

The next lemma compares the defining polynomials of the corresponding blocks and establishes a criterion for recovering their linear factors. 
Its proof uses the monomial basis of Lemma~\ref{lem:basis}.

\begin{lemma}\label{lem:factors}
Let $F:R\to R'$ be an integral graded ring isomorphism with legal orders chosen as in Lemma~\ref{lem:triangular}. 
For a corresponding block $j$, write 
\[F(x_j)=\delta_j y_j+\ell_j,\;\;\text{ where }\;\; \delta_j\in\{1,-1\} \text{ and } \ell_j\in(R'_{\le j-1})_1,\]
and set 
\[\lambda_r=\delta_j(F(\alpha_{j,r})-\ell_j) \;\;\text{ with }\;\; \nu_r=\alpha'_{j,r} \text{ for } 1\le r\le d_j.\] 
Let $T$ be an indeterminate. Then
\begin{equation}\label{eq:normalized-polynomial}
\prod_{r=1}^{d_j}(T-\lambda_r)=\prod_{r=1}^{d_j}(T-\nu_r)\;\; \text{ in }\;\; R'_{\le j-1}[T].
\end{equation}
In particular, $\sum_r\lambda_r^k=\sum_r\nu_r^k$ for every $k\ge1$.

Moreover, let $B$ be the ring of the form \eqref{eq:ring} with generators $z_1,\ldots,z_s$ and the corresponding block sizes $e_1,\ldots,e_s$. 
Suppose that $\beta_1,\ldots,\beta_t$ and $\gamma_1,\ldots,\gamma_t$ are linear forms whose coefficients of $z_i$ are integers between $0$ and $e_i-1$. 
If \[\prod_{r=1}^t(T-\beta_r)=\prod_{r=1}^t(T-\gamma_r)\quad\text{in }(B\otimes_{\Z}\Q)[T],\] 
then the lists $(\beta_1,\ldots,\beta_t)$ and $(\gamma_1,\ldots,\gamma_t)$ coincide up to permutation.
\end{lemma}
\begin{proof}
Let $A=R'_{\le j-1}$ and $w=y_j$. Since $w-\lambda_r=\delta_j F(x_j-\alpha_{j,r})$ holds, both products in \eqref{eq:normalized-polynomial} vanish at $w$. 
Denote the polynomials on the left and right of
\eqref{eq:normalized-polynomial} by $P(T)$ and $Q(T)$, respectively.
Since both are monic of degree $d_j$, their leading terms cancel,
so we can write
$P(T)-Q(T)=\sum_{k=0}^{d_j-1}a_kT^k$ with $a_k\in A$.
Since $P(w)=Q(w)=0$, we obtain $\sum_{k=0}^{d_j-1}a_kw^k=0$.
By Lemma~\ref{lem:basis}, $1,w,\ldots,w^{d_j-1}$ are linearly independent over $A$. Hence all $a_k$ vanish, proving \eqref{eq:normalized-polynomial}. 
The common coefficients give equal elementary symmetric sums,
and each power sum is a polynomial with integer coefficients in these sums.
For example, $\sum_r\lambda_r^2=(\sum_r\lambda_r)^2-2\sum_{r<s}\lambda_r\lambda_s$,
and similarly for the $\nu_r$.
Thus $\sum_r\lambda_r^k=\sum_r\nu_r^k$ for every $k\ge1$.

For the last assertion, work in $B_{\Q}=B\otimes_{\Z}\Q$. 
Since $B_{\Q}$ is finite-dimensional and graded, every element of positive degree is nilpotent. 
Thus $\exp(a)=\sum_{k\ge0}a^k/k!$ is a finite sum for $a\in(B_{\Q})_1$. 
Let $b_i=\exp(z_i)-1$. For $0\le n_i<e_i$, the lowest-degree term of $\prod_i b_i^{n_i}$ is the standard monomial $\prod_i z_i^{n_i}$. 
By Lemma~\ref{lem:basis}, the standard monomials $\prod_i z_i^{n_i}$ with $0\le n_i<e_i$ form a $\Q$-basis of $B_{\Q}$, 
so the products $\prod_i b_i^{n_i}$ also form a basis. 
Furthermore, we have 
\[\exp\!\left(\sum_{i=1}^s n_i z_i\right)=\prod_{i=1}^s(1+b_i)^{n_i}=\sum_{k_1=0}^{n_1}\cdots\sum_{k_s=0}^{n_s}\left(\prod_{i=1}^s\binom{n_i}{k_i}\right)\prod_{i=1}^s b_i^{k_i}.\]
Ordering the tuples of indices by total degree, the coefficient matrix relative to the basis $\{\prod_{i=1}^s b_i^{k_i}:0\le k_i<e_i\}$ is triangular with diagonal entries one. 
Hence, the elements $\exp(\sum_{i=1}^s n_i z_i)$ with $0\le n_i<e_i$ also form a $\Q$-basis of $B_{\Q}$. 
By comparing coefficients in $\prod_{r=1}^t(T-\beta_r)=\prod_{r=1}^t(T-\gamma_r)$, 
we obtain the equality of the elementary symmetric functions of $(\beta_1,\ldots,\beta_t)$ and $(\gamma_1,\ldots,\gamma_t)$.
Thus $\sum_{r=1}^t\beta_r^k=\sum_{r=1}^t\gamma_r^k$ for every $k\ge0$.
Consequently, \[\sum_{r=1}^t\exp(\beta_r)=\sum_{r=1}^t\exp(\gamma_r).\]
Each of $\exp(\beta_r)$ and $\exp(\gamma_r)$ belongs to the exponential basis above.
Equality of the sums and uniqueness of basis coefficients give a permutation
$\pi$ such that $\exp(\beta_r)=\exp(\gamma_{\pi(r)})$ for every $r$.
Comparing degree-one parts gives $\beta_r=\gamma_{\pi(r)}$, proving the assertion.
\end{proof}

\subsection{Proof of Theorem~\ref{thm:main}: the case \eqref{eq:unit}}

First, we prove the main theorem when at least one of the two generalized Bott manifolds satisfies \textup{(U)}. 
We may assume that $R'$ does. 

\begin{proposition}\label{prop:unit}
Let $R$ and $R'$ be as in Lemma~\ref{lem:triangular}, and suppose that $R'$ satisfies \textup{(U)}. 
For every integral graded isomorphism $F:R\to R'$, choose corresponding legal orders as in Lemma~\ref{lem:triangular}. 
Then, for each block $j$, there is a permutation $\pi_j$ of $\{1,\ldots,d_j\}$ such that
\[  F(x_j-\alpha_{j,r})    =\delta_j\bigl(y_j-\alpha'_{j,\pi_j(r)}\bigr)  \qquad(1\le r\le d_j),\]
where $\delta_j$ is the coefficient of $y_j$ in $F(x_j)$.
\end{proposition}
\begin{proof}
Fix a block $j$ and consider the linear forms $\lambda_r$ and $\nu_r$ in Lemma~\ref{lem:factors}. 
Write $\lambda_r=\sum_{k<j}a_{kr}y_k$ and $\nu_r=\sum_{k<j}\eta_{kr}y_k$.
For each fixed $h<j$, set $a_r:=a_{hr}$ and $\eta_r:=\eta_{hr}$.
Since $R'$ satisfies \textup{(U)}, we have $\eta_r\in\{0,1\}$ and $a_r\in\Z$. 

By \eqref{eq:normalized-polynomial}, the first and second power sums of the two lists coincide. 
Since all defining relations have degree at least three by our assumption, the comparison of the coefficients of $y_h$ and $y_h^2$ yields 
\[\sum_r a_r=\sum_r\eta_r \;\;\text{ and }\;\; \sum_r a_r^2=\sum_r\eta_r^2=\sum_r\eta_r. \]
Hence, $\sum_r a_r(a_r-1)=0$. 
Since $a(a-1)\ge0$ for every integer $a$, we conclude that $a_r\in\{0,1\}$ for all $r$. 
As this holds for every $h<j$, all coefficients of $\lambda_r$ and $\nu_r$ are either zero or one. 
By Lemma~\ref{lem:factors}, there is a permutation $\pi_j$ with $\lambda_r=\nu_{\pi_j(r)}=\alpha'_{j,\pi_j(r)}$ for every $r$.
By substituting into $F(x_j-\alpha_{j,r})=\delta_j(y_j-\lambda_r)$, which follows from the definitions of $F(x_j)$ and $\lambda_r$ in Lemma~\ref{lem:factors}, 
we conclude that $F(x_j-\alpha_{j,r})=\delta_j(y_j-\alpha'_{j,\pi_j(r)})$, as required. 
\end{proof}

\subsection{Proof of Theorem~\ref{thm:main}: the case \eqref{eq:fano}} 

Next, we consider the case where both satisfy \eqref{eq:fano}. 
Unlike the case \eqref{eq:unit}, the coefficients need not be zero or one, so we prepare a lemma on power sums of integers. 

\begin{lemma}\label{lem:moments}
Let $s\ge3$ be an integer and let $(a_r)$ and $(b_r)$ be tuples of integers with the same length satisfying 
\[ b_r\ge0,\;\; \sum_r b_r\le s \;\text{ and }\; \sum_r a_r^k=\sum_r b_r^k\text{ for }1\le k\le s. \]
Then the lists $(a_r)$ and $(b_r)$ agree up to permutation.
\end{lemma}
\begin{proof}
Let $T$ be the set of distinct positive entries of $(b_r)$. If $T=\emptyset$, i.e., $b_r=0$ for any $r$, then the equality for $k=2$ implies $a_r=0$ for any $r$. 
Otherwise, let \[ Q(t)=t(t-1)\prod_{h\in T\setminus\{1\}}(t-h)^2.\]
This polynomial is nonnegative at every integer, vanishes on each $b_r$, and is positive at every negative integer. 

Now, we show that $a_r\ge0$ for every $r$. 
When $\deg Q\le s$, write $Q(t)=\sum_{k=1}^s q_kt^k$. 
Then \[\sum_r Q(a_r)=\sum_{k=1}^s q_k\sum_r a_r^k.\]
By replacing each power sum $\sum_r a_r^k$ by $\sum_r b_r^k$, we have $\sum_r Q(a_r)=\sum_r Q(b_r)=0$. 
Since $Q(a_r)\ge0$, each of them must be zero. Since $Q(t)$ is strictly positive at negative integers, every $a_r$ must be nonnegative. 

Let $\deg Q>s$. 
Put $\ell=|T|$. Since every element of $T$ occurs among $(b_r)$, we have $\sum_{h\in T}h\le\sum_r b_r\le s$.
If $1\in T$, then $\deg Q=2\ell$. Moreover, since $T$ is a set of $\ell$ distinct positive integers, we also have $\sum_{h\in T}h\ge\ell(\ell+1)/2$. 
Hence, $s \geq \ell(\ell+1)/2$. 
For $\ell\ge3$, we have $s\ge2\ell=\deg Q$; for $\ell=1$, we have $\deg Q=2\le s$. 
Thus, $\deg Q>s$ implies that $\ell=2$ and $s=3$. 
Let $T=\{1,h\}$. By our assumption, we have $2\le h$ and $1+h\le3$, so $T=\{1,2\}$. 

If $1\notin T$, then $\deg Q=2\ell+2$ and $\sum_{h\in T}h\ge\ell(\ell+3)/2$.
For $\ell\ge3$, this gives $s\ge2\ell+2=\deg Q$.
If $\ell=1$, the inequality $3\le s<\deg Q=4$ forces $s=3$, and the unique element of $T$ should be between $2$ and $3$, so $T=\{2\}$ or $\{3\}$. 
If $\ell=2$, then $5\le s<\deg Q=6$, forcing $s=5$ and $T=\{2,3\}$. 
Hence, the only possibilities are 
\[ (s,T)=(3,\{1,2\}),\ (3,\{2\}),\ (3,\{3\}),\ (5,\{2,3\}).\]
\begin{itemize}
\item For $(5,\{2,3\})$, we may use $t(t-1)(t-2)(t-3)$: it has degree four, is nonnegative at integers, and is positive at negative integers. 
\item For $(3,\{1,2\})$ and $(3,\{2\})$, we have $\sum_r a_r^2=\sum_r b_r^2\le5$, so $|a_r|\le2$. 
The polynomial $t(t-1)(t-2)$ is nonpositive at these integers and strictly negative for negative values. 
Its sum is zero by the first three moment equalities, again excluding negative entries. 
\item For $(3,\{3\})$, we have $\sum_r a_r(a_r-1)(a_r-2)=6$ and $\sum_r a_r^2=9$. 
The first equality requires some $a_r\ge3$, and the second forces the list to be $(3,0,\ldots,0)$. 
\end{itemize}
Both lists consist of nonnegative integers with the same sum, which is at most $s$. 
Hence each list has at most $s$ nonzero entries. 
Removing all zero entries and then appending zeros, we obtain two lists of length $s$ with the same first $s$ power sums. 
For a list $(u_1,\ldots,u_s)$, set $p_k:=\sum_{i=1}^s u_i^k$ and let $\sigma_k$ denote its elementary symmetric sums.
Then $\prod_{i=1}^s(T-u_i)=T^s-\sigma_1T^{s-1}+\cdots+(-1)^s\sigma_s$.
Starting with $\sigma_0=1$, the relations $k\sigma_k=\sum_{i=1}^k(-1)^{i-1}\sigma_{k-i}p_i$ for $1\le k\le s$ recursively determine all these coefficients from the first $s$ power sums.
The two lists have the same first $s$ power sums, so they define the same monic polynomial. 
Its roots, counted with multiplicity, are the entries of either list, so the lists coincide up to permutation.
Therefore, the positive entries of the original lists agree with multiplicities. 
Since the original lists have the same length, the multiplicities also agree, as desired. 
\end{proof}

For a generator $z$ of either presentation and a degree-one element $u$ of the same ring, write $[z]u$ for the coefficient of $z$ in $u$.

\begin{lemma}\label{lem:fano-form}
Suppose that both presentations satisfy \eqref{eq:fano}, and let $F:R\to R'$ be an integral graded ring isomorphism with legal orders chosen as in Lemma~\ref{lem:triangular}.
Let $j$ be the first block for which no permutation $\pi$ satisfies
\[F(x_j-\alpha_{j,r})=\delta_j(y_j-\alpha'_{j,\pi(r)})\qquad(1\le r\le d_j).\]
Then $d_j=4$, and there is a block $p<j$ with $d_p=3$ such that
\[c_{p,j,q}=c'_{p,j,q'}=2\]
for some $q,q'\in\{1,\ldots,4\}$. All other coefficients with first index $p$ vanish in the respective presentations.
Moreover, $\delta_j=-\delta_p$ and
\[[y_p]F(x_p)=[y_p]F(x_j)=\delta_p \;\;\text{ and }\;\; [y_p]F(x_i)=0\quad(i<j,\ i\ne p).\]

We may move $p$ immediately before $j$ in both legal orders while preserving the triangular form of $F$.
Write $y=y_p$, $w=y_j$ and $\alpha_r=\alpha'_{p,r}$ for $1\le r\le3$, and let $e_k$ be the $k$th elementary symmetric function of $\alpha_1,\alpha_2,\alpha_3$.
Then the two lists of Lemma~\ref{lem:factors} at block $j$ are, up to separate permutations,
\[\begin{aligned}
(\lambda_1,\lambda_2,\lambda_3,\lambda_4)&=(e_1-y,y+\alpha_1,y+\alpha_2,y+\alpha_3),\\
(\nu_1,\nu_2,\nu_3,\nu_4)&=(2y,e_1-\alpha_1,e_1-\alpha_2,e_1-\alpha_3).
\end{aligned}\]
In particular, 
\begin{equation}\label{eq:fano-quartic}
f'_j(w)=(w-2y)\prod_{r=1}^3\bigl(w-(e_1-\alpha_r)\bigr).
\end{equation}
\end{lemma}
\begin{proof}
Fix $h<j$, and put $a_r=[y_h]\lambda_r$ and $b_r=[y_h]\nu_r$ for $1\le r\le d_j$.
Setting $y_h=t$ and all other variables preceding $j$ to zero defines a homomorphism
\[R'_{\le j-1}\longrightarrow\Z[t]/(t^{d_h}).\]
Indeed, $f'_h$ maps to $t^{d_h}$, the earlier relations map to zero, and for $h<i<j$, at least one factor of $f'_i$ maps to zero by \eqref{eq:zero}.
Applying this homomorphism to the power sums in Lemma~\ref{lem:factors} and using \eqref{eq:fano}, we have
\[\sum_r a_r^k=\sum_r b_r^k\quad(1\le k<d_h),\qquad b_r\ge0 \;\;\text{ and }\;\; \sum_r b_r\le d_h-1.\]

If $d_h\ge4$, the two coefficient lists agree up to permutation by Lemma~\ref{lem:moments}.
Suppose $d_h=3$. If every $b_r$ is zero or one, the first two power sums imply $\sum_r a_r(a_r-1)=0$.
Each summand is a nonnegative integer, so every $a_r$ is zero or one, and the first power sums give the same number of ones in both lists.
Otherwise, $(b_r)=(2,0,\ldots,0)$ up to permutation. In this case $\sum_r a_r=2$ and $\sum_r a_r^2=4$, so $(a_r)$ is either $(2,0,\ldots,0)$ or $(-1,1,1,1,0,\ldots,0)$ up to permutation.

If the coefficient lists agreed up to permutation for every $h<j$, all coefficients of $y_h$ in the $\lambda_r$ and $\nu_r$ would lie between $0$ and $d_h-1$.
Lemma~\ref{lem:factors} would then identify the linear forms up to permutation, contrary to the choice of $j$.
Thus there is a block $p<j$ with $d_p=3$ such that, up to separate permutations,
\[\bigl([y_p]\nu_r\bigr)_{r=1}^{d_j}=(2,0,\ldots,0) \;\;\text{ and }\;\;
  \bigl([y_p]\lambda_r\bigr)_{r=1}^{d_j}=(-1,1,1,1,0,\ldots,0).\]

Let $y=y_p$ and $\epsilon=\delta_p$. Since $d_p=3$ and one coefficient $c'_{p,j,r}$ equals two, all other coefficients with first index $p$ in $R'$ vanish by \eqref{eq:fano}.
By triangularity, $[y]F(x_p)=\epsilon$ and $[y]F(x_i)=0$ for $i<p$.
We show by induction that $[y]F(x_i)=0$ also for $p<i<j$.
At such a block $i$, the linear factors correspond under $F$ by the choice of $j$, and $[y]\alpha'_{i,r}=0$ for every $r$.
Comparing the coefficients of $y$ and using the induction hypothesis, we have
\[[y]F(x_i)=[y]F(\alpha_{i,r})=\epsilon c_{p,i,r}\qquad(1\le r\le d_i).\]
At least one $c_{p,i,r}$ is zero by \eqref{eq:zero}, so $[y]F(x_i)=0$.

At block $j$, it follows that $[y]F(\alpha_{j,r})=\epsilon c_{p,j,r}$. By the definition of $\lambda_r$,
\[[y]\lambda_r=b+\sigma c_{p,j,r},\qquad b=-\delta_j[y]F(x_j) \;\;\text{ and }\;\; \sigma=\delta_j\epsilon.\]
Since $\sigma\in\{1,-1\}$, the largest and smallest $c_{p,j,r}$ differ by two, as do the largest and smallest $[y]\lambda_r$.
The $c_{p,j,r}$ are nonnegative, at least one is zero, and their sum is at most $d_p-1=2$. Hence one equals two and all the others are zero.
By \eqref{eq:fano}, all coefficients with first index $p$ outside block $j$ also vanish in $R$.
Thus the list of $[y]\lambda_r$ consists of one $b+2\sigma$ and $d_j-1$ copies of $b$.
If $d_j>4$, the list $(-1,1,1,1,0,\ldots,0)$ would contain three distinct values. Hence $d_j=4$.
The value occurring three times is $b=1$, and the remaining value is $b+2\sigma=-1$.
Thus $\sigma=-1$, $\delta_j=-\epsilon$ and $[y]F(x_j)=\epsilon$.

In both legal orders, the only arrow from $p$ goes to $j$, so we may move $p$ immediately before $j$.
Since $[y]F(x_i)=0$ for every block moved past $p$, the triangular form of $F$ is preserved.
Let $D$ be the subring of $R'$ generated by the variables preceding $p$ in this order. Then
\[A=R'_{\le j-1}=D[y]/(f'_p(y)),\qquad f'_p(y)=\prod_{r=1}^3(y-\alpha_r)=y^3-e_1y^2+e_2y-e_3.\]
By Lemma~\ref{lem:basis}, $D$ is torsion-free and $A$ is free over $D$ with basis $1,y,y^2$.

After separate permutations, write
\[(\nu_r)=(2y+\beta_0,\beta_1,\beta_2,\beta_3) \;\;\text{ and }\;\;
  (\lambda_r)=(-y+\gamma,y+\gamma_1,y+\gamma_2,y+\gamma_3),\]
where $\beta_0,\ldots,\beta_3,\gamma,\gamma_1,\gamma_2,\gamma_3\in D_1$.
Put $N=\sum_{r=0}^3\beta_r$. The first power sums give $\gamma+\sum_{r=1}^3\gamma_r=N$.
Comparing the coefficients of $y$ in the second power sums, we have $2(N-2\gamma)=4\beta_0$.
In $\sum_r\lambda_r^3$ and $\sum_r\nu_r^3$, the terms of $y$-degree at least two are $2y^3+3Ny^2$ and $8y^3+12\beta_0y^2$, respectively.
Using $y^3=e_1y^2-e_2y+e_3$ and comparing the coefficients of $y^2$, we obtain
\[N=4\beta_0+2e_1 \;\;\text{ and hence }\;\; \gamma=\beta_0+e_1.\]

The polynomial identity of Lemma~\ref{lem:factors} now reads
\[(T+y-\gamma)\prod_{r=1}^3(T-y-\gamma_r)
  =(T-2y-\beta_0)\prod_{r=1}^3(T-\beta_r)\qquad\text{in }A[T].\]
Substituting $T=2y+\beta_0$ and $T=\gamma-y$, respectively, we find that
\[(3y-e_1)\prod_{r=1}^3(y-u_r)=0\]
for each of the two triples
\[(u_1,u_2,u_3)=(\gamma_1-\beta_0,\gamma_2-\beta_0,\gamma_3-\beta_0)
  \;\;\text{ and }\;\; (u_1,u_2,u_3)=(\gamma-\beta_1,\gamma-\beta_2,\gamma-\beta_3).\]
In both cases $\sum_{r=1}^3u_r=e_1$, by the formulas for $N$ and $\gamma$.
Hence the two monic cubics $\prod_{r=1}^3(T-u_r)$ and $f'_p(T)$ have the same coefficient of $T^2$, so their difference is $cT+d$ for some $c,d\in D$.
Since $f'_p(y)=0$ in $A$, we have $(3y-e_1)(cy+d)=0$.
The coefficients of $y^2$ and $y$ in the basis $1,y,y^2$ are $3c$ and $3d-e_1c$, respectively.
Thus $c=d=0$, and for either triple we have
\[\prod_{r=1}^3(T-u_r)=\prod_{r=1}^3(T-\alpha_r)\qquad\text{in }D[T].\]

To apply Lemma~\ref{lem:factors}, fix a generator $y_i$ of $D$ and put $t_i=[y_i]e_1$ and $b_i=[y_i]\beta_0$.
These are nonnegative integers. The sums of the coefficients from block $i$ into blocks $p$ and $j$ are $t_i$ and $[y_i]N=4b_i+2t_i$, respectively.
Hence $3t_i+4b_i\le d_i-1$ by \eqref{eq:fano}.
The equality of the two cubics implies equality of the second power sums.
Since all defining relations have degree at least three, we may compare the coefficients of $y_i^2$ to obtain
\[\sum_{r=1}^3([y_i]u_r)^2=\sum_{r=1}^3([y_i]\alpha_r)^2\le t_i^2,\]
where the inequality follows from $[y_i]\alpha_r\ge0$ and $\sum_{r=1}^3[y_i]\alpha_r=t_i$.
Thus the coefficients of $y_i$ in $u_r+e_1$ and $\alpha_r+e_1$ all lie between $0$ and $2t_i\le d_i-1$.
Replacing $T$ by $T-e_1$ in the cubic identity and applying Lemma~\ref{lem:factors} in $D$, we conclude that each triple $(u_1,u_2,u_3)$ agrees with $(\alpha_1,\alpha_2,\alpha_3)$ up to permutation.

In particular, after permuting $\beta_1,\beta_2,\beta_3$, we have $\beta_r=\beta_0+e_1-\alpha_r$ for $1\le r\le3$.
Since $e_1-\alpha_r$ is the sum of the other two $\alpha$'s, every coefficient of $\beta_r$ is at least the corresponding coefficient of $\beta_0$.
For each generator $y_i$ of $D$, at least one of $\beta_0,\beta_1,\beta_2,\beta_3$ has zero $y_i$-coefficient by \eqref{eq:zero}.
Hence $[y_i]\beta_0=0$ for every $i$, so $\beta_0=0$ and $\gamma=e_1$.
The first triple now identifies $\gamma_1,\gamma_2,\gamma_3$ with $\alpha_1,\alpha_2,\alpha_3$ up to permutation.
Substituting these forms into the two lists proves the assertion.
\end{proof}

\begin{proposition}\label{prop:fano-exception}
Suppose that the assumptions of Lemma~\ref{lem:fano-form} hold and use the same notation.
Recall that $w=y_j$ and $y=y_p$. Then the substitution
\[\Theta(w)=y+e_1-w \;\;\text{ and }\;\; \Theta(y_i)=y_i\quad(i\ne j)\]
defines an integral graded ring involution of $R'$.
Moreover, for each $i\le j$, there is a permutation $\pi_i$ of $\{1,\ldots,d_i\}$ such that
\[(\Theta\circ F)(x_i-\alpha_{i,r})=
\begin{cases}
\delta_i(y_i-\alpha'_{i,\pi_i(r)}) & \text{if }i<j,\\
-\delta_j(y_j-\alpha'_{j,\pi_j(r)}) & \text{if }i=j.
\end{cases}\]
Furthermore, $(\Theta\circ F)(R_{\le k})=R'_{\le k}$ for every $k$.
\end{proposition}
\begin{proof}
First, we show that $c_{j,k,r}=c'_{j,k,r}=0$ for every $k>j$ and $r$. 

Let $\epsilon=\delta_p$. By Lemma~\ref{lem:fano-form}, the only nonzero coefficient with first index $p$ in either presentation is the coefficient $2$ at block $j$. Moreover,
\[[y]F(x_p)=[y]F(x_j)=\epsilon \;\;\text{ and }\;\; [y]F(x_i)=0\quad(i<j,\ i\ne p).\]
Suppose that $c_{j,k,r}>0$ for some $k>j$, and choose the smallest such $k$. We show by induction that $[y]F(x_i)=0$ for $j<i<k$. 
Indeed, for such an index $i$, the induction hypothesis and the vanishing of $c_{p,i,r}$ and $c_{j,i,r}$ give $[y]F(\alpha_{i,r})=0$ for every $r$. 
Also, $[y]\alpha'_{i,r}=c'_{p,i,r}=0$. By comparing the coefficients of $y^2$ in the second power sums of Lemma~\ref{lem:factors}, we obtain $d_i([y]F(x_i))^2=0$. 
Hence $[y]F(x_i)=0$, completing the induction. Here we use the fact that all defining relations have degree at least three.
At block $k$, the same argument gives \[\sum_{r=1}^{d_k}\bigl(\epsilon c_{j,k,r}-[y]F(x_k)\bigr)^2=0.\]
Thus $\epsilon c_{j,k,r}=[y]F(x_k)$ for every $r$. Since some $c_{j,k,r}$ is zero by \eqref{eq:zero}, we have $[y]F(x_k)=0$ and $c_{j,k,r}=0$ for every $r$, a contradiction. 

Next, we consider the coefficients $c'_{j,k,r}$. For $u\in(R_{\le j})_1$, we have \[[y]F(u)=\epsilon\bigl([x_p]u+[x_j]u\bigr).\]
By Lemma~\ref{lem:triangular}, we have $[x_j]F^{-1}(y_i)=0$ for $i<j$, while $[x_j]F^{-1}(y_j)=\delta_j=-\epsilon$. Hence 
\[[x_p]F^{-1}(y_p)=[x_p]F^{-1}(y_j)=\epsilon \;\;\text{ and }\;\; [x_p]F^{-1}(y_i)=0\quad(i<j,\ i\ne p).\]
By applying the preceding argument to $F^{-1}$ with $x_p$ in place of $y$, we obtain $c'_{j,k,r}=0$ for every $k>j$ and $r$. 
Therefore, every defining relation of $R'$ other than $f'_j$ is independent of $w$.

By \eqref{eq:fano-quartic}, we have the identity \[f'_j(y+e_1-w)-f'_j(w)=f'_p(y)(2w-y-e_1).\]
Since $f'_p(y)=f'_j(w)=0$ in $R'$, we obtain $f'_j(\Theta(w))=0$. All other defining relations are fixed by $\Theta$. 
Moreover, $\Theta$ fixes $y$ and $e_1$, so $\Theta^2(w)=w$.
Thus $\Theta$ defines an integral graded ring involution of $R'$. 

Now, we verify the asserted identities for the linear factors. By Lemma~\ref{lem:fano-form}, the four elements $\delta_jF(x_j-\alpha_{j,r})$ are 
\[w+y-e_1,\;\;w-y-\alpha_1,\;\;w-y-\alpha_2 \;\;\text{ and }\;\;w-y-\alpha_3\]
up to permutation. Since
\[\Theta(w+y-e_1)=-(w-2y) \;\;\text{ and }\;\;\Theta(w-y-\alpha_r)=-\bigl(w-(e_1-\alpha_r)\bigr)\]
for $r=1,2,3$, \eqref{eq:fano-quartic} gives the required identities for block $j$. 
For $i<j$, the identities remain unchanged because $\Theta$ fixes every element of $R'_{\le j-1}$.

Finally, $\Theta$ fixes $R'_{\le k}$ pointwise for $k<j$. For $k\ge j$, we have $\Theta(w)=-w+y+e_1\in R'_{\le k}$. Since $\Theta^2$ is the identity, 
$\Theta(R'_{\le k})=R'_{\le k}$ for every $k$. Hence $(\Theta\circ F)(R_{\le k})=R'_{\le k}$, as required.
\end{proof}

\begin{proposition}\label{prop:fano}
Let $R$ and $R'$ be as in Lemma~\ref{lem:triangular}, and suppose that both presentations satisfy \eqref{eq:fano}. 
Let $F:R\to R'$ be an integral graded ring isomorphism. 
Then, after suitable legal reorderings, $d_j=d'_j$ for every $j$, and there is an integral graded ring automorphism $\Phi$ of $R'$ with the following property. 
For each block $j$, there are a sign $\epsilon_j\in\{1,-1\}$ and a permutation $\pi_j$ of $\{1,\ldots,d_j\}$ such that 
\[(\Phi\circ F)(x_j-\alpha_{j,r})=\epsilon_j\bigl(y_j-\alpha'_{j,\pi_j(r)}\bigr)\qquad(1\le r\le d_j).\]
\end{proposition}
\begin{proof}
Choose legal orders as in Lemma~\ref{lem:triangular}, so that $d_j=d'_j$ for every $j$ and $F(R_{\le k})=R'_{\le k}$ for every $k$. 
Start with $\Phi$ equal to the identity and put $G=\Phi\circ F$. 
If the displayed identity holds for $G$ at every block, then the assertion follows. 
Otherwise, let $j$ be the first block at which the identity fails. 
The reordering in Lemma~\ref{lem:fano-form} moves $p$ immediately before $j$ in both presentations, so the same pairs of blocks still precede $j$. 
By Proposition~\ref{prop:fano-exception}, there is an involution $\Theta$ of $R'$ such that 
the displayed identity holds for $\Theta\circ G$ at block $j$ and at every preceding block. 
Moreover, $(\Theta\circ G)(R_{\le k})=R'_{\le k}$ for every $k$. 
Thus we may replace $\Phi$ by $\Theta\circ\Phi$ and apply the same argument to the new map $G=\Phi\circ F$. 
At each step, the displayed identity holds for at least one more block at the beginning of the order. 
After at most $m$ steps, it holds at every block, as required. 
\end{proof}

\subsection{Proof of Theorem~\ref{thm:main}}
Now, we are ready to prove Theorem~\ref{thm:main}. 

Let $F:H^*(X;\Z)\to H^*(Y;\Z)$ be a graded ring isomorphism. If at least one of $X$ and $Y$ satisfies \textup{(U)}, 
then we may assume that $Y$ does so by interchanging the two manifolds if necessary. 
Proposition~\ref{prop:unit} shows that the linear forms $x_j-\alpha_{j,r}$ and $y_j-\alpha'_{j,s}$ correspond up to permutations and signs within each block.
If neither manifold satisfies \textup{(U)}, then both satisfy \eqref{eq:fano}, 
and Proposition~\ref{prop:fano} provides such a correspondence after composing $F$ with a graded automorphism of $H^*(Y;\Z)$.

In either case, signed fan equivalence follows from the characterization given after Definition~\ref{def:signed}. 
Hence $X$ and $Y$ are diffeomorphic by \cite[Lemma~2.3]{HKM}, as required.

\bigskip
\section{Counterexamples when the hypotheses are removed}\label{sec:examples}

In this section, we show that the assumptions of Theorem~\ref{thm:main} cannot be omitted in general.

These examples show that an isomorphism of integral cohomology rings need not imply signed fan equivalence. 
Remark that they do not settle the cohomological rigidity problem.

First, we verify that \eqref{eq:unit} and \eqref{eq:fano} are independent even when all primitive collections have at least three rays.

\begin{example}\label{ex:independent-hypotheses}
Consider the following two fans associated with generalized Bott manifolds. 
Take a lattice whose basis is $e_1,e_2,u_1,u_2,u_3$ and let $A$ be the fan whose primitive collections are given by 
$P_1=\{e_1,e_2,-e_1-e_2+u_1+u_2+u_3\}$ and $P_2=\{u_1,u_2,u_3,-u_1-u_2-u_3\}$ and whose primitive relations are 
\[\sum_{v\in P_1}v=u_1+u_2+u_3 \;\;\text{ and }\;\; \sum_{v\in P_2}v=0. \]
Note that their degrees are $0$ and $4$ and all nonzero coefficients are one, so $A$ satisfies \eqref{eq:unit} but does not satisfy \eqref{eq:fano}. 
On the other hand, take a lattice whose basis is $f_1,f_2,w_1,w_2$ and let $B$ be the fan whose primitive collections are $Q_1=\{f_1,f_2,-f_1-f_2+2w_1\}$ and $Q_2=\{w_1,w_2,-w_1-w_2\}$ 
and whose primitive relations are \[\sum_{v\in Q_1}v=2w_1 \;\;\text{ and }\;\;\sum_{v\in Q_2}v=0.\] 
Their degrees are $1$ and $3$. Hence $B$ satisfies \eqref{eq:fano} but does not satisfy \eqref{eq:unit}. 
\end{example}

Next, we show that the restriction on the sizes of primitive collections is necessary even when both \eqref{eq:unit} and \eqref{eq:fano} hold.
\begin{proposition}\label{prop:counterexample-quadratic}
For every even integer $D\ge4$, there are two generalized Bott manifolds $X_D$ and $Y_D$ of dimension $D+2$ with isomorphic integral cohomology rings 
whose primitive collections have sizes $D$, $2$ and $3$, such that both fans satisfy \eqref{eq:unit} and \eqref{eq:fano} but are not signed fan equivalent.
\end{proposition}
\begin{proof}
Let $e_1,\ldots,e_{D-1},u,v_1,v_2$ be a basis of a lattice. Consider the primitive collections 
\[P_1=\left\{e_1,\ldots,e_{D-1},-\sum_{i=1}^{D-1}e_i+u+v_1\right\},\;\; P_2=\{u,-u\} \;\text{ and }\;P_3=\{v_1,v_2,-v_1-v_2\}. \]
For the second fan, take a basis $f_1,\ldots,f_{D-1},s,t_1,t_2$ and the primitive collections 
\[Q_1=\left\{f_1,\ldots,f_{D-1},-\sum_{i=1}^{D-1}f_i+s+t_1\right\}, \;\; Q_2=\{s,-s+t_2\} \;\text{ and }\;Q_3=\{t_1,t_2,-t_1-t_2\}.\]
In each case, the cones are generated by subsets containing no entire primitive collection. 
By these, we can construct complete nonsingular fans whose associated toric varieties are generalized Bott manifolds. 

The primitive relations of the first fan are
\[\sum_{v\in P_1}v=u+v_1,\;\; \sum_{v\in P_2}v=0 \;\;\text{ and }\;\;\sum_{v\in P_3}v=0,\]
whereas those of the second fan are 
\[\sum_{v\in Q_1}v=s+t_1,\;\; \sum_{v\in Q_2}v=t_2 \;\;\text{ and }\;\; \sum_{v\in Q_3}v=0.\]
In particular, both satisfy \eqref{eq:unit} and \eqref{eq:fano}. 

Their cohomology rings are
\[\begin{aligned}
H^*(X_D;\Z)&=\frac{\Z[x,p,y]}{(x^D,p(p-x),y^2(y-x))} \;\;\text{ and}\\
H^*(Y_D;\Z)&=\frac{\Z[X,P,Y]}{(X^D,P(P-X),Y(Y-X)(Y-P))}.
\end{aligned}\]
Consider the following linear transformation 
\[x\longmapsto X-2P,\qquad p\longmapsto X-P \;\;\text{ and }\;\; y\longmapsto Y-P, \] 
which is a unimodular map. 
Under this substitution, $p(p-x)$ maps to $-P(P-X)$. Moreover, we also have 
\[(X-2P)^2=X^2 \;\;\text{ and }\;\; (Y-P)^2(Y-X+P)=Y(Y-X)(Y-P)\]
modulo $P(P-X)$. 
Since $D$ is even, the change of variables identifies the two defining ideals. Hence, this induces a graded ring isomorphism between two cohomology rings. 

Now, we show that the fans are not signed fan equivalent. 
Since $D\ge4$, a signed fan equivalence would take the unique primitive collection $P_2$ of size two to $Q_2$. 
The vectors in $P_2$ span a line, while those in $Q_2$ are linearly independent. 
Hence the two fans are not signed fan equivalent.
\end{proof}

Next, we keep the restriction on sizes of primitive collections but remove both \eqref{eq:unit} and \eqref{eq:fano}. 

\begin{proposition}\label{prop:counterexample-coefficients}
There are two two-stage generalized Bott manifolds  with isomorphic integral cohomology rings 
whose primitive collections have sizes $3$ and $4$ but whose fans are not signed fan equivalent. Both manifolds fail conditions \eqref{eq:unit} and \eqref{eq:fano}. 
\end{proposition}
\begin{proof}
Let $e_1,e_2,u_1,u_2,u_3$ be a basis of a lattice. Consider the primitive collections
\[P_1=\{e_1,e_2,-e_1-e_2+3u_2+3u_3\} \;\;\text{ and }\;\;P_2=\{u_1,u_2,u_3,-u_1-u_2-u_3\}.\]
For the second fan, let $f_1,f_2,w_1,w_2,w_3$ be a basis of a lattice and consider the primitive collections
\[Q_1=\{f_1,f_2,-f_1-f_2+w_1+w_2+4w_3\} \;\;\text{ and }\;\;Q_2=\{w_1,w_2,w_3,-w_1-w_2-w_3\}.\]
The primitive relations of the first fan are 
\[\sum_{v\in P_1}v=3u_2+3u_3 \;\;\text{ and }\;\; \sum_{v\in P_2}v=0 \]
and the ones of the second fan are 
\[\sum_{v\in Q_1}v=w_1+w_2+4w_3 \;\;\text{ and }\;\; \sum_{v\in Q_2}v=0.\]
In both cases, the degrees of primitive collections are $-3$ and $4$, and coefficients greater than one occur. 
Hence both manifolds fail conditions \eqref{eq:unit} and \eqref{eq:fano}.

Let $X$ and $Y$ be the generalized Bott manifolds associated with these fans, respectively. 
Then their cohomology rings are 
\[H^*(X;\Z)=\frac{\Z[x,y]}{(x^3,y^2(y-3x)^2)} \;\;\text{ and }\;\;H^*(Y;\Z)=\frac{\Z[X,Y]}{(X^3,Y(Y-X)^2(Y-4X))},\]
respectively. By an identity \[Y^2(Y-3X)^2-4X^3Y=Y(Y-X)^2(Y-4X),\]
we see that $x\mapsto X$ and $y\mapsto Y$ define an integral graded ring isomorphism. 

A signed fan equivalence would identify the unique primitive collections $P_1$ and $Q_1$ of size three.
Modulo $3$, the sum of the vectors in $P_1$ is zero, whereas the vectors in $Q_1$ are linearly independent. 
Linear independence modulo $3$ is preserved by a lattice isomorphism and by changes of sign. 
Therefore, the two fans are not signed fan equivalent.
\end{proof}

The examples in this section show that the integral cohomology ring does not determine the signed fan of an arbitrary generalized Bott manifold. 
Whether it determines the diffeomorphism type within the full class of generalized Bott manifolds remains open.

\end{document}